\documentclass[10pt,reqno]{amsart}
\usepackage{amsmath,amssymb,amsthm}
\usepackage[a4paper,margin=1in]{geometry}
\usepackage{xcolor}
\usepackage{microtype}
\usepackage[hidelinks]{hyperref}
\hypersetup{pdftitle={Rigidity for Schwarz lemmas on Kähler manifolds},
  pdfauthor={Haojie Chen, Kefeng Liu, and Xiaolan Nie}}
\newtheorem{theorem}{Theorem}[section]
\newtheorem{lemma}[theorem]{Lemma}
\newtheorem{proposition}[theorem]{Proposition}
\newtheorem{corollary}[theorem]{Corollary}
\theoremstyle{definition}
\newtheorem{example}[theorem]{Example}
\theoremstyle{remark}
\newtheorem{remark}[theorem]{Remark}
\DeclareMathOperator{\Ric}{Ric}
\DeclareMathOperator{\tr}{tr}

\DeclareMathOperator{\Vol}{Vol}
\newcommand{\Scal}{\operatorname{Scal}_{\mathbb C}}
\title{Rigidity for Schwarz lemmas on K\"ahler manifolds}
\author{Haojie Chen}
\address{(\textup{Haojie Chen}) Department of Mathematics, Zhejiang Normal University, Jinhua Zhejiang, 321004, China}
\email{chj@zjnu.edu.cn}
\author{Kefeng Liu}
\address{(\textup{Kefeng Liu}) Mathematical Sciences Research Center,
Chongqing University of Technology,\newline Chongqing 400054, China}
\email{kefengliu@cqut.edu.cn}
\author{Xiaolan Nie}
\address{(\textup{Xiaolan Nie}) Department of Mathematics, Zhejiang Normal University, Jinhua Zhejiang, 321004, China}
\email{nie@zjnu.edu.cn}
\date{}
\subjclass[2020]{Primary 32Q45, 53C55; Secondary 32M15}
\keywords{Schwarz lemma, holomorphic sectional curvature, ramification divisor, Siegel space}
\def\CleanSubmission{1}
\newif\ifmarkchanges
\ifdefined\CleanSubmission\markchangesfalse\else\markchangestrue\fi
\definecolor{revisionink}{RGB}{144,32,45}
\newcommand{\chg}[1]{{\ifmarkchanges\color{revisionink}\fi#1}}
\newenvironment{changed}{\ifmarkchanges\color{revisionink}\fi}{}
\newcommand{\revnote}[1]{\ifmarkchanges\par\smallskip\noindent
  {\small\color{revisionink}\itshape Revision note.\ #1\par}\smallskip\fi}
\begin{document}
\begin{abstract}
We study equality at a point in the Schwarz lemmas of Yau, Royden,
and Ni for holomorphic maps between K\"ahler manifolds. In the trace
estimates we determine the rank and the induced metric on the local
image. In Ni's metric estimate, \chg{when the source curvature bound is negative,} equality of the two Hermitian forms at one point forces a
totally geodesic homothetic immersion. We give a uniform trace gap
on a fixed compact source and describe the directions of equality
on a complex hyperbolic ball. Examples show the role of the K\"ahler
hypothesis. Finally, we integrate the Schwarz calculation to give an
intersection inequality with a correction from the divisorial
zeros of the maximal minors of the differential.
\end{abstract}

\maketitle

\ifmarkchanges
\smallskip
\noindent{\small\textbf{Revision key.}\quad
\textcolor{revisionink}{Dark red marks substantive changes to the December 4 manuscript.}
Italic notes identify deletions.\par}
\medskip
\fi

\section{Introduction}

The Ahlfors--Schwarz lemma \cite{Ah} says that if \(f\) is a
holomorphic map from the unit disk \(\mathbb D\) to a Riemann surface
with a conformal metric \(ds^2\) of Gaussian curvature at most \(-1\),
then
\begin{equation}\label{1.1}
 f^*ds^2\le ds_{\mathbb D}^2,
\end{equation}
where \(ds_{\mathbb D}^2\) is the Poincar\'e metric of curvature \(-1\).
Heins \cite{Hein} proved that if equality in \eqref{1.1} holds at
one point of \(\mathbb D\), it holds throughout \(\mathbb D\), and
\(f\) is an isometric immersion. This generalizes the equality case
of the classical Schwarz lemma. Royden \cite{RO2} and Minda \cite{Mi}
later gave different proofs. For extensions of the Ahlfors--Schwarz
lemma to higher dimensions, see
\cite{CN,CCL,Chern,Lu,Ni1,Ni2,RO1,XYY,YC,Ya1} and so on.

In this paper, we study the equality cases of the Schwarz lemmas of
Yau, Royden, and Ni on K\"ahler manifolds. All manifolds are connected,
and \(m=\dim_{\mathbb C}M\) denotes the complex dimension of the source.
We begin with Yau's estimate \cite{Ya1}.

\begin{theorem}[Yau]\label{Yau}
Let \((M,g)\) be a complete K\"ahler manifold with \(\Ric_g\ge kg\),
where \(k\le0\). Let \((N,h)\) be a Hermitian manifold whose
holomorphic bisectional curvature is bounded above by \(K<0\).
Then every holomorphic map \(f:M\to N\) satisfies
\begin{equation}\label{Yau2}
 \|df\|^2\le \frac{k}{K},
\end{equation}
where \(\|df\|^2=\tr_g(f^*h)\).
\end{theorem}

\chg{Chen and Nie \cite{CN} showed that} if equality in \eqref{Yau2} holds
at one point, then it holds on \(M\), and \(df\) is parallel and has
constant rank. When the target is K\"ahler, we determine this rank
and the induced metric.

\begin{theorem}\label{main}
Under the hypotheses of Theorem~\ref{Yau}, suppose that \((N, h)\) is
K\"ahler and \(k<0\). If \(\|df\|^2(p)=k/K\) at some \(p\in M\),
then the following hold.
\begin{enumerate}
\item[(i)] The map \(f\) has constant rank one. Each point has a
neighborhood \(U\) such that \(f(U)\) is an embedded totally
geodesic holomorphic curve of curvature \(K\).
\item[(ii)] For each such \(U\), the restriction
\(f:(U,(k/K)g)\to(f(U),h)\) is a Riemannian submersion. More precisely,
\(f^*h=(k/K)g(P\,\cdot,P\,\cdot)\) on \(M\), where \(P\) is the parallel
orthogonal projection onto \((\ker df)^\perp\).
\end{enumerate}
\end{theorem}

For a K\"ahler target, Royden \cite{RO1} obtained a trace estimate
under an upper bound on the holomorphic sectional curvature.

\begin{theorem}[Royden]\label{Ro1}
Let \((M,g)\) be complete K\"ahler with \(\Ric_g\ge kg\), \(k\le0\),
and let \((N,h)\) be K\"ahler with holomorphic sectional curvature at
most \(K<0\). Then every holomorphic map \(f:M\to N\) satisfies,
\begin{equation}\label{Ro2}
 \|df\|^2\le \frac{2d}{d+1}\frac{k}{K},
\end{equation}
where \(d\) is the maximal complex rank of \(df\).
\end{theorem}

The equality case of Royden's estimate has the following form.

\begin{theorem}\label{main2}
Under the hypotheses of Theorem~\ref{Ro1}, assume \(k<0\) and \(d>0\). Let \(c_d=2k/((d+1)K)\).
If equality in \eqref{Ro2} holds at some point of \(M\), then the
following hold.
\begin{enumerate}
\item[(i)] The map \(f\) has constant rank \(d\). Each point has a
neighborhood \(U\) such that \(f(U)\) is an embedded totally geodesic
complex submanifold of constant holomorphic sectional curvature \(K\).
\item[(ii)] For each such \(U\), the
restriction \(f:(U,c_dg)\to(f(U),h)\) is a Riemannian submersion.
More precisely, \(f^*h=c_dg(P\,\cdot,P\,\cdot)\) on \(M\), where \(P\)
is the parallel orthogonal projection onto \((\ker df)^\perp\).
In particular, if \(d=m\), the map \(f\) is a homothetic immersion.
\end{enumerate}
\end{theorem}

Every rank \(1\le d\le m\) occurs in Theorem~\ref{main2}.
Take \(M=\mathbb H^d\times M_0\), where \(\mathbb H^d\) is
complex hyperbolic space of holomorphic sectional curvature \(-1\),
and \(M_0\) is a complete K\"ahler manifold of dimension \(m-d\)
with Ricci curvature bounded below by \(-(d+1)/2\).
Projection to the first factor has rank \(d\) and attains equality
in \eqref{Ro2}.

In \cite{Ni2}, Ni proves a Schwarz lemma in which the metric-decreasing constant involves only the holomorphic sectional curvatures of the source and target manifolds. In what follows,
\(H_g\) and \(H_h\) denote the holomorphic sectional curvatures of the
K\"ahler metrics \(g\) and \(h\), respectively.

\begin{theorem}[Ni]\label{Ni1}
Let \((M,g)\) and \((N,h)\) be K\"ahler, with \(M\) complete and
its holomorphic bisectional curvature bounded below. Suppose that
\(H_g\ge K_1\) and \(H_h\le K_2\), where \(K_1\le0\) and \(K_2<0\).
Then every holomorphic map \(f:M\to N\) satisfies
\[
 f^*h\le \frac{K_1}{K_2}g .
\]
\end{theorem}

Ni proves this estimate by a viscosity argument for the squared operator norm
\[
 \|df\|^2_0(p)=\sup_{0\ne v\in T_p^{1,0}M}\frac{|df_p(v)|^2_h}{|v|^2_g}.
\]
He shows that $\|df\|^2_0\leq K_1/K_2$. This function can fail to be smooth. To treat equality of the metrics, we apply
Royden's trick and the strong minimum principle to the smooth function
\(mK_1/K_2-\|df\|^2\) and prove the following.

\begin{theorem}\label{main3}
Under the hypotheses of Theorem~\ref{Ni1}, suppose \(K_1<0\).
If \(f^*h=(K_1/K_2)g\) at some point of \(M\), then the following hold.
\begin{enumerate}
\item[(i)] The equality \(f^*h=(K_1/K_2)g\) holds throughout \(M\),
and \(f\) is a totally geodesic immersion.
\item[(ii)] \(H_g\equiv K_1\) and \(H_h(df_p(v))=K_2\) for every
\(p\in M\) and every nonzero \(v\in T_p^{1,0}M\).
\end{enumerate}
\end{theorem}

We also consider the elementary symmetric functions of the pullback
metric. For a nonnegative Hermitian endomorphism \(A\) with eigenvalues
\(x_1,\ldots,x_m\), write
\[
 S_r(A)=\sum_{i_1<\cdots<i_r}x_{i_1}\cdots x_{i_r},
 \qquad 1\le r\le m .
\]
Thus \(S_1(A)=\tr A\) and \(S_m(A)=\det A\). For a holomorphic map
\(f:(M,g)\to(N,h)\), we can apply these functions to \(A=g^{-1}f^*h\),
which is the bundle endomorphism of \(T^{1,0}M\) given by
\chg{\(g(AX,\bar Y)=f^*h(X,\bar Y)\)} for any \((1,0)\) vectors \(X\) and \(Y\).
\chg{Ni's theorem bounds each eigenvalue of \(A\) by \(K_1/K_2\).
Taking products gives the numerical inequalities below.
Their equality case follows from Theorem~\ref{main3}.}

\begin{theorem}\label{symmetric}
Under the hypotheses of Theorem~\ref{Ni1}, the following inequalities hold.
\begin{equation}\label{sym-est-intro}
 S_r(g^{-1}f^*h)\le \binom mr(K_1/K_2)^r,\qquad 1\le r\le m .
\end{equation}
If \(K_1<0\) and equality holds at some point for one \(r\), then
\begin{enumerate}
\item[(i)] \(f\) has rank \(m\) everywhere and is totally geodesic.
\item[(ii)] \(f^*h=(K_1/K_2)g\) on \(M\).
\item[(iii)] \(H_g\equiv K_1\) and \(H_h(df_p(v))=K_2\) for every
\(p\in M\) and every nonzero \(v\in T_p^{1,0}M\).
\end{enumerate}
\end{theorem}

Taking \(r=m\) and integrating \eqref{sym-est-intro} gives the following consequence.

\begin{corollary}\label{1.8}
Let \(M,N\) be compact complex hyperbolic manifolds of the same
dimension, both of holomorphic sectional curvature \(-1\).
For any holomorphic map \(f:M\to N\) of positive degree,
\[
 \deg(f)\Vol(N)\le\Vol(M).
\]
Equality holds precisely when \(f\) is an isometric covering.
\end{corollary}

From Theorem~\ref{main3}, \chg{if \(K_1<0\), \(H_g\ge K_1\) and
\(H_g\not\equiv K_1\),} then \(f^*h\ne(K_1/K_2)g\) at every
point. This gives the strict trace estimate
\(\|df\|^2<mK_1/K_2\). If \(M\) is compact, there is a uniform trace
gap for holomorphic maps to K\"ahler manifolds with the same curvature bound.

\begin{proposition}\label{ext:gap}
Let \((M,g)\) be a compact K\"ahler manifold of dimension \(m\).
Suppose that \(H_g\ge K_1\) for a constant \(K_1<0\), with strict
inequality in at least one tangent direction. Then there is a number
\(0<\delta<1\), depending only on \((M,g)\) and \(K_1\), such that
every holomorphic map \(f:(M,g)\to(N,h)\) to a K\"ahler manifold with
\(H_h\le K_2<0\) satisfies
\begin{align*}
 \tr_g f^*h &\le m(1-\delta)\frac{K_1}{K_2},\\
 S_r(g^{-1}f^*h)&\le\binom mr(1-\delta)^r
  \left(\frac{K_1}{K_2}\right)^r,\qquad 2\le r\le m.
\end{align*}
\end{proposition}

The inequality of Ni has been generalized to almost Hermitian manifolds
in \cite{CN}. It is natural to ask whether the rigidity result of
Theorem~\ref{main3} can be generalized to the non-K\"ahler setting.
In Section~\ref{sec:examples}, we show by examples how metric
equality can fail to propagate on a Hermitian source and how
operator-norm equality can be confined to part of a K\"ahler source.

In the last section, we apply the Schwarz calculation to derive some
intersection inequalities. Let \(f:(M,g)\to(N,h)\) be a holomorphic
map between K\"ahler manifolds with maximal complex rank \(d>0\).
The \(d\)-th exterior power \(s=\bigwedge^d df\) is a holomorphic
section of
\(\operatorname{Hom}(\bigwedge^d T^{1,0}M,
                     f^*\bigwedge^d T^{1,0}N)\).
In local holomorphic frames, its components are precisely the
\(d\)-minors of the Jacobian matrix of \(df\). The ideal sheaf generated
by these minors is independent of the frames. Its order along a prime
divisor is the least vanishing order of its generators. Let \(R_d\)
be the effective divisor defined by these orders. It is called the
divisor of maximal minors of \(f\) (see Section~\ref{sec:applications}).
\chg{In intersection products \(K_M\) denotes \(c_1(K_M)\).}

\begin{theorem}\label{thm:divisor}
Suppose that \(M\) is compact with nef canonical bundle \(K_M\).
Assume the bisectional curvatures of \(h\) are nonpositive on the
image of \(df\) and \(H_h\le K_2<0\). Let
\(c_d=-2/((d+1)K_2)\). Then
\begin{equation}\label{ext:minors-bound}
 K_M^m\ge
 \left(\frac1{2\pi c_d}\right)^d\binom md
 \left[f^*\omega_h\right]^d\cdot K_M^{m-d}
 +\frac md R_d\cdot K_M^{m-1}.
\end{equation}
If \(M\) carries a K\"ahler--Einstein metric \(\omega\) with
\(\Ric(\omega)=-\omega\) and \(d\ge2\), equality in
\eqref{ext:minors-bound} implies that \chg{\(f:(M,g_\omega)\to(N,h)\)
is totally geodesic of constant rank \(d\) and
\(f^*h=c_d g_\omega(P\,\cdot,P\,\cdot)\) on \(M\). Here \(g_\omega\)
is the metric associated with \(\omega\), and \(P\) is the parallel
\(g_\omega\)-orthogonal projection onto \((\ker df)^{\perp_{g_\omega}}\).}
\end{theorem}

We then apply the intersection inequality to study maps to the Siegel
modular variety. Recall that the bounded realization of Siegel space
\(\mathfrak H_g\) is the space of complex symmetric \(g\times g\)
matrices with singular values less than one (see \cite{Mok} or
Section~\ref{sec:applications}). There is a natural action of
\(\operatorname{Sp}(2g,\mathbb R)\) on \(\mathfrak H_g\). The Siegel
modular variety is the quotient space
\(\mathcal A_g=\operatorname{Sp}(2g,\mathbb Z)\backslash\mathfrak H_g\).
It is the coarse moduli space of principally polarized abelian
varieties and plays a fundamental role in arithmetic geometry.
For applications of inequalities for maps to moduli spaces,
see \cite{LiuModuli,LiuHeights}. Denote by \(\mathcal A_g[\ell]\) the
Siegel modular variety of full level \(\ell\ge3\) and by \(\lambda\)
the determinant of its Hodge bundle.

\begin{corollary}\label{cor:siegel-minors}
Let \(M\) be a compact K\"ahler manifold of complex dimension \(m\)
with \(K_M\) nef. Let \(f:M\to\mathcal A_g[\ell]\) be a holomorphic
map of maximal differential rank \(d>0\). Assume that every symmetric
matrix in the image of \(df\) has rank at most \(r\), where
\(1\le r\le g\). Set \(T=\min\{2dr/(d+1),g\}\). Then
\begin{equation}\label{ext:siegel-intersection}
 K_M^m\ge\binom md\left(\frac{2d}{T}\right)^d c_1(f^*\lambda)^d
 \cdot K_M^{m-d}+\frac md R_d\cdot K_M^{m-1}.
\end{equation}
In particular, when \(d=m\) the coefficient of \(c_1(f^*\lambda)^m\)
is \(\max\{(m+1)/r,\,2m/g\}^m\).
\end{corollary}

For maps from complete K\"ahler manifolds of finite volume into
\chg{\(\mathcal A_g[\ell]\), we also obtain a trace estimate
(see Proposition~\ref{ext:finite-volume}).}

The structure of the paper is as follows. In Section~\ref{sec:preliminaries},
we give the preliminary background and results. In Section~\ref{sec:trace},
we prove Theorems~\ref{main} and~\ref{main2}. In Section~\ref{sec:metric},
we prove Theorems~\ref{main3} and~\ref{symmetric} and
\chg{Proposition~\ref{ext:gap}.} We also study equality in the
operator-norm estimate on a complex ball. In Section~\ref{sec:examples},
we provide \chg{three} explicit examples. In Section~\ref{sec:applications},
we apply the Schwarz calculation to derive intersection inequalities
and study maps to the Siegel modular variety.

\section{Preliminaries}\label{sec:preliminaries}

We fix our curvature conventions and recall three results used in the
proofs. Let $(M,J,g)$ be a K\"ahler manifold. Its fundamental form
$\omega(X,Y)=g(JX,Y)$ is closed and its Levi-Civita connection satisfies
$\nabla J=0$. Write $\langle\, ,\,\rangle$ for the metric and put
\begin{align*}
 R(X,Y)Z&=\nabla_X\nabla_Y Z-\nabla_Y\nabla_X Z-\nabla_{[X,Y]}Z,\\
 R(X,Y,Z,W)&=\langle R(X,Y)Z,W\rangle .
\end{align*}
We extend $g$ and $R$ complex linearly. The K\"ahler symmetries give
\[
 R(X,Y,JZ,JW)=R(X,Y,Z,W)=R(Z,W,X,Y)
\]
for real tangent vectors $X,Y,Z,W$. Given nonzero vectors
$\xi=(X-iJX)/\sqrt2$ and $\eta=(Y-iJY)/\sqrt2$ of type $(1,0)$, their
holomorphic bisectional curvature is
\[
 B(\xi,\eta)=\frac{R(\xi,\bar\xi,\eta,\bar\eta)}{|\xi|^2|\eta|^2}
            =\frac{R(X,JX,JY,Y)}{|X|^2|Y|^2}.
\]
Here $|\xi|^2=\langle\xi,\bar\xi\rangle=|X|^2$, and similarly for $\eta$.
The holomorphic sectional curvature is
$H(\xi)=B(\xi,\xi)=R(X,JX,JX,X)/|X|^4$.
In a unitary frame $e_1,\ldots,e_m$ of $T_p^{1,0}M$, write
$R_{i\bar j k\bar l}=R(e_i,\bar e_j,e_k,\bar e_l)$. With the usual
summation convention we have
\[
 B(\xi,\eta)=
 \frac{R_{i\bar j k\bar l}\xi^i\bar\xi^j\eta^k\bar\eta^l}
 {(\sum_i|\xi^i|^2)(\sum_k|\eta^k|^2)},\qquad
 H(\xi)=\frac{R_{i\bar j k\bar l}\xi^i\bar\xi^j\xi^k\bar\xi^l}
 {(\sum_i|\xi^i|^2)^2}.
\]
The Ricci curvature is
\[
 \Ric_g(\xi,\bar\eta)=\sum_{i=1}^m R(\xi,\bar\eta,e_i,\bar e_i)
                       =\sum_{i=1}^m R(e_i,\bar e_i,\xi,\bar\eta).
\]

For a holomorphic map $f:M\to N$, let $df:T^{1,0}M\to f^*T^{1,0}N$
be its differential. At a point $p$ of positive rank $d$ there are
unitary frames $e_1,\ldots,e_m$ at $p$ and $E_1,\ldots,E_n$ at $f(p)$
such that
\begin{equation}
 df_p(e_i)=\lambda_iE_i\quad(1\le i\le d),\qquad
 df_p(e_i)=0\quad(i>d),
\end{equation}
with $\lambda_1\ge\cdots\ge\lambda_d>0$. In these diagonalizing frames,
\[
 \|df\|^2(p)=\tr_g(f^*h)(p)=\sum_{i=1}^d\lambda_i^2,\qquad
 \|df\|^2_0(p)=\sup_{0\ne\xi\in T_p^{1,0}M}\frac{|df_p(\xi)|^2_h}{|\xi|^2_g}=\lambda_1^2.
\]
We denote by $\nabla$ the induced Chern connection on
$\operatorname{Hom}(T^{1,0}M,f^*T^{1,0}N)$. The Schwarz calculation
applied to the holomorphic section $df$ gives the following identity
\cite{Lu,YZ,Ya1}.

\begin{lemma}
Let $f:(M,g)\to(N,h)$ be a holomorphic map between Hermitian manifolds
and let $\Delta=\tr_g(\sqrt{-1}\,\partial\bar\partial)$ be the complex
Laplacian of $g$. In diagonalizing frames at $p$ and $f(p)$ one has
\begin{equation}\label{2.5}
\begin{aligned}
 (\Delta\|df\|^2)(p)
 &=|\nabla df|^2(p)+\sum_{i=1}^d\lambda_i^2\Ric_g(e_i,\bar e_i)\\
 &\qquad-\sum_{i,j=1}^d\lambda_i^2\lambda_j^2
                      R_h(E_i,\bar E_i,E_j,\bar E_j).
\end{aligned}
\end{equation}
For a Hermitian manifold, $R_h$ denotes the Chern curvature tensor of $h$ and $\Ric_g$ denotes the second Chern Ricci tensor,
the contraction over the first pair of curvature indices.
\end{lemma}

The following algebraic inequality is due to Royden \cite{RO1}.
See also \cite{Ni1,WWY}.

\begin{lemma}\label{roy}
Let $E_1,\ldots,E_d$ be orthonormal tangent vectors of a K\"ahler
manifold $(N,h)$ at a point $q$. Suppose $H_h\le K<0$ on their
complex span. For $\lambda_i>0$ and $u=\sum_i\lambda_i^2$, one has
\[
 \sum_{i,j=1}^d\lambda_i^2\lambda_j^2R_h(E_i,\bar E_i,E_j,\bar E_j)
 \le\frac K2\left(u^2+\sum_i\lambda_i^4\right)
 \le\frac{K(d+1)}{2d}u^2 .
\]
Equality holds in both inequalities precisely when
$\lambda_1=\cdots=\lambda_d$ and $H_h=K$ in every direction in the span of $E_1,\ldots,E_d$.
\end{lemma}

\begin{proof}
For $\theta=(\theta_1,\ldots,\theta_d)\in[0,2\pi]^d$, set
\[
 X_\theta=\sum_{i=1}^d\lambda_i e^{\sqrt{-1}\theta_i} E_i .
\]
Let $\operatorname{Av}_\theta$ denote the normalized average over $[0,2\pi]^d$.
By the K\"ahler symmetry, we obtain
\begin{align*}
 &\operatorname{Av}_\theta R_h(X_\theta,\overline{X_\theta},
                              X_\theta,\overline{X_\theta})\\
 =&
 2\sum_{i,j=1}^d\lambda_i^2\lambda_j^2 R_h(E_i,\bar E_i,E_j,\bar E_j)
   -\sum_{i=1}^d\lambda_i^4 H_h(E_i).
\end{align*}
Since $\{E_1,\ldots,E_d\}$ is orthonormal,
$|X_\theta|_h^2=\sum_{i=1}^d\lambda_i^2$. As $H_h\le K<0$, it follows that
\begin{align}\label{twoine}
 \sum_{i,j=1}^d\lambda_i^2\lambda_j^2 R_h(E_i,\bar E_i,E_j,\bar E_j)
 \le\frac K2\left[\left(\sum_{i=1}^d\lambda_i^2\right)^2+
                    \sum_{i=1}^d\lambda_i^4\right]
 \le\frac{K(d+1)}{2d}\left(\sum_{i=1}^d\lambda_i^2\right)^2 ,
\end{align}
where we use the Cauchy--Schwarz inequality in the second inequality.
Equality in the last inequality holds if and only if
$\lambda_1=\cdots=\lambda_d$. Note that $R_h(X_\theta,\overline{X_\theta}, X_\theta,\overline{X_\theta})=H_h(X_\theta)(\sum_{i=1}^d\lambda_i^2)^2$ as $|X_\theta|_h^4=(\sum_{i=1}^d\lambda_i^2)^2$. Thus the first inequality in (\ref{twoine}) becomes an equality precisely when $$\operatorname{Av}_\theta H_h(X_\theta)=K\  \text{and}\  H_h(E_i)= K, \ \  1\leq i\leq d.$$
As $H_h(X_\theta)$ is continuous in $\theta$ and $H_h(X_\theta)\leq K$, this is equivalent to $H_h(X_\theta)=K$ for any $\theta=(\theta_1,\ldots,\theta_d)\in[0,2\pi]^d$. Here $\lambda_i$ are arbitrary positive numbers, thus the first equality  in (\ref{twoine}) holds if and only if $H_h(X)=K$ for every nonzero $X$ in the span of $E_1,\ldots,E_d$. Then we finish the proof.
\end{proof}

We shall use the following result on the equality case of the Schwarz lemmas of Yau and Royden.

\begin{proposition}[{\cite{CN}}]\label{prop3.1}
If equality in \eqref{Yau2} or \eqref{Ro2} holds at some point of $M$,
then equality holds on $M$, the map $f$ has constant rank, and
$\nabla df=0$.
\end{proposition}

\section{Proofs of Theorems \ref{main} and \ref{main2}}\label{sec:trace}

We first record a consequence of metric compatibility.

\begin{lemma}\label{parallel}
Let $f:(M,g)\to(N,h)$ be a smooth map between manifolds with metric
connections. If $\nabla df=0$, then $f^*h$ is parallel.
\end{lemma}

\begin{proof}
For local vector fields $X,Y,Z$ on $M$,
\begin{align*}
 (\nabla_X f^*h)(Y,Z)
 &=X\bigl(f^*h(Y,Z)\bigr)-f^*h(\nabla_XY,Z)-f^*h(Y,\nabla_XZ)\\
 &=h((\nabla_Xdf)Y,df(Z))+h(df(Y),(\nabla_Xdf)Z).
\end{align*}
Both terms vanish if $\nabla df=0$.
\end{proof}

\begin{proof}[Proof of Theorem~\ref{main}]
By Proposition~\ref{prop3.1}, equality in \eqref{Yau2} at a point gives
$\|df\|^2\equiv k/K$ and $\nabla df=0$. Substitution in \eqref{2.5}
at any point yields
\begin{align*}
 0&=\sum_{i=1}^d\lambda_i^2\Ric_g(e_i,\bar e_i)
  -\sum_{i,j=1}^d\lambda_i^2\lambda_j^2 R_h(E_i,\bar E_i,E_j,\bar E_j)\\
 &\ge \frac{k^2}{K}-K\sum_{i,j=1}^d\lambda_i^2\lambda_j^2
   =\frac{k^2}{K}-K\left(\frac{k}{K}\right)^2=0.
\end{align*}
Each curvature term attains its bound, so $\Ric_g(e_i,\bar e_i)=k$
and $B_h(E_i,E_j)=K$ for $1\le i,j\le d$.

Suppose $d\ge2$. For $0\le\theta\le2\pi$ put
\[
 U=\frac{E_1+e^{i\theta}E_2}{\sqrt2},\qquad
 V=\frac{E_1-e^{i\theta}E_2}{\sqrt2}.
\]
The curvature bound $B_h\le K$ gives $\int_0^{2\pi}B_h(U,V)\,d\theta\le2\pi K$.
On expanding the curvature tensor, the terms with nonzero phase
integrate to zero. The mixed terms of phase zero cancel in pairs by
the K\"ahler symmetries. Hence
\[
 \int_0^{2\pi}B_h(U,V)\,d\theta
 =\frac{\pi}{2}\bigl(H_h(E_1)+H_h(E_2)\bigr)=\pi K.
\]
This contradicts $K<0$. Thus $d=1$. By the constant rank theorem each
point has a neighborhood whose image is an embedded holomorphic
curve. Since $\nabla df=0$, its second fundamental form vanishes and
its curvature is $H_h(E_1)=K$.

By Lemma~\ref{parallel}, $f^*h$ is parallel. The orthogonal projection
$P$ onto $(\ker df)^\perp$ is also parallel, since $df$ is parallel.
The only positive squared singular value of $df$ is $k/K$, so
$f^*h=(k/K)g(P\,\cdot,P\,\cdot)$ everywhere. This gives the claimed
local Riemannian submersion for the rescaled metric.
\end{proof}

\begin{proof}[Proof of Theorem~\ref{main2}]
By Proposition~\ref{prop3.1}, equality in \eqref{Ro2} makes $df$
parallel of constant rank $d$ and gives
$\|df\|^2=2dk/((d+1)K)$ throughout $M$. Applying \eqref{2.5} and
Lemma~\ref{roy} at any point, we obtain
\begin{align*}
 0&=\sum_{i=1}^d\lambda_i^2\Ric_g(e_i,\bar e_i)
 -\sum_{i,j=1}^d\lambda_i^2\lambda_j^2R_h(E_i,\bar E_i,E_j,\bar E_j)\\
 &\ge\frac{2d}{d+1}\frac{k^2}{K}
 -\frac{K(d+1)}{2d}\left(\frac{2d}{d+1}\frac{k}{K}\right)^2=0.
\end{align*}
It follows that $\Ric_g(e_i,\bar e_i)=k$ for $1\le i\le d$.
Equality in Lemma~\ref{roy} gives
$\lambda_1^2=\cdots=\lambda_d^2=2k/((d+1)K)$ and $H_h=K$ in every
image tangent direction. The constant rank theorem again gives
embedded local images. They are totally geodesic since $\nabla df=0$,
so their induced metrics have constant holomorphic sectional
curvature $K$. With $P$ as above and $c_d=2k/((d+1)K)$, the singular
values give $f^*h=c_d g(P\,\cdot,P\,\cdot)$ on $M$. This gives the
local submersion after rescaling by $c_d$.
\end{proof}

The subbundles $\ker df$ and $(\ker df)^\perp$ are parallel and
invariant under $J$. Let $\pi:\widetilde M\to M$ be the universal
cover of $M$ and $\widetilde f=f\circ\pi$. By completeness and the
de Rham theorem, $\widetilde M$ splits isometrically as
$\widetilde M=M_0\times M_1$ such that $TM_0=\ker d\widetilde f$
and $TM_1=(\ker d\widetilde f)^\perp$. The splitting is holomorphic
because the complex structure is parallel. Then we have the following corollary.

\begin{corollary}\label{split}
Under the hypotheses of Theorem~\ref{main2}, assume
$\|df\|^2(p)=2dk/((d+1)K)$ at some point $p$.
Then the universal cover of $M$ admits a holomorphic and isometric splitting
\[
 \widetilde M=M_0\times M_1 ,
\]
with $\dim_{\mathbb C}M_1=d$. The lift $\widetilde f=f\circ\pi$
is constant on the $M_0$-factor and induces a totally geodesic holomorphic
immersion $f_1:M_1\longrightarrow N$ satisfying $f_1^*h=c_dg_1$.
Moreover, $M_1$ is the simply connected complex space form with
holomorphic sectional curvature $2k/(d+1)$.
\end{corollary}

For $d=m$, the factor $M_0$ is a point. This gives the following consequence.

\begin{corollary}\label{fullrank}
Under the hypotheses of Theorem~\ref{main2}, suppose the maximal rank
is $m$ and $\|df\|^2(p)=2mk/((m+1)K)$ at some point $p$. Then
$f^*h=(2k/((m+1)K))g$ on $M$ and $(M,g)$ has constant holomorphic
sectional curvature $2k/(m+1)$.
\end{corollary}

\section{Rigidity and symmetric extensions of Ni's Schwarz lemma}\label{sec:metric}

In this section we prove Theorems~\ref{main3} and~\ref{symmetric}
and Proposition~\ref{ext:gap}.

We first recall the scalar curvature bound obtained by averaging the
holomorphic sectional curvature \cite{Z}.

\begin{lemma}\label{scalar}
Let $g$ be a K\"ahler metric on a complex manifold of dimension $m$.
If $H_g\ge K_1$, then
\[
 \Scal(g):=\tr_g\Ric_g\ge \frac{m(m+1)}2K_1.
\]
\end{lemma}

\begin{proof}
Let $S^{2m-1}\subset T_p^{1,0}M$ be the unit sphere with respect to $g$.
Let $dV$ be the normalized volume form induced by $g$, so that
$\int_{S^{2m-1}}dV=1$. For $v=\sum_{i=1}^m v_i e_i$ with respect
to a unitary frame, the unitary invariance of $dV$, together with
$\int_{S^{2m-1}}dV=1$, yields
\[
 \int_{S^{2m-1}} v_i\bar v_j v_k\bar v_l\,dV
 =\frac{\delta_{ij}\delta_{kl}+\delta_{il}\delta_{kj}}{m(m+1)} .
\]
Using this identity and the K\"ahler symmetries of the curvature tensor,
we obtain
\[
 \int_{S^{2m-1}}R_g(v,\bar v,v,\bar v)\,dV
 =\frac{1}{m(m+1)}\sum_{i,j,k,l=1}^m
   R_{i\bar j k\bar l}\bigl(\delta_{ij}\delta_{kl}+\delta_{il}\delta_{kj}\bigr)
 =\frac{2}{m(m+1)}\Scal(g).
\]
Since $|v|_g=1$ on the unit sphere, $R_g(v,\bar v,v,\bar v)=H_g(v)$.
Therefore $H_g\ge K_1$ implies
\[
 \Scal(g)\ge\frac{m(m+1)}2K_1 .\qedhere
\]
\end{proof}

\begin{proof}[Proof of Theorem~\ref{main3}]
By Theorem~\ref{Ni1},
\[
 0\le f^*h\le \frac{K_1}{K_2}g .
\]
Thus $\|df\|^2=\tr_g(f^*h)\le mK_1/K_2$. Set
$w=mK_1/K_2-\|df\|^2$. The smooth function $w$ is nonnegative.
At the point $p$ of metric equality, $df_p$ is injective and $w(p)=0$.

Fix a connected, relatively compact coordinate neighborhood $U$ of $p$.
There is a constant $C\ge0$ such that $\Ric_g\le Cg$ on $U$.
At $x\in U$, let $d_x$ be the rank of $df_x$ and choose diagonalizing
frames with $df_x(e_i)=\lambda_i E_i$ for $1\le i\le d_x$.
Set $\lambda_i=0$ for $d_x<i\le m$. Since
$0\le\lambda_i^2\le K_1/K_2$, Lemma~\ref{scalar} gives
\begin{align*}
 \sum_{i=1}^{d_x}\lambda_i^2\Ric_g(e_i,\bar e_i)
 &=\frac{K_1}{K_2}\Scal(g)-
   \sum_{i=1}^{m}\left(\frac{K_1}{K_2}-\lambda_i^2\right)
                    \Ric_g(e_i,\bar e_i)\\
 &\ge \frac{m(m+1)}2\frac{K_1^2}{K_2}
       -C\left(\frac{mK_1}{K_2}-\sum_{i=1}^{d_x}\lambda_i^2\right)\\
 &=\frac{m(m+1)}2\frac{K_1^2}{K_2}-Cw .
\end{align*}
On the target side, Lemma~\ref{roy} bounds the curvature sum in
\eqref{2.5} above by $K_2(m+1)\|df\|^4/(2m)$, since $K_2<0$ and
$d_x\le m$. At a zero of $df$ this bound also holds. Substitution
in \eqref{2.5} gives
\begin{align}
 -\Delta w
 &\ge |\nabla df|^2+\frac{m(m+1)}2\frac{K_1^2}{K_2}-Cw
      -\frac{K_2(m+1)}{2m}\left(\frac{mK_1}{K_2}-w\right)^2\notag\\
 &=|\nabla df|^2-\bigl(C-(m+1)K_1\bigr)w
             -\frac{K_2(m+1)}{2m}w^2 .\label{3.8}
\end{align}
The quadratic term is nonnegative, so
$(\Delta-C+(m+1)K_1)w\le0$ on $U$. As $K_1<0$, the zeroth-order
coefficient is negative. The strong minimum principle
\cite[Theorem~3.5]{GT} gives $w=0$ on $U$. Applying the same
argument at each zero shows that the zero set of $w$ is open.
It is closed and nonempty, hence $w\equiv0$ by connectedness.

It follows that $\sum_{i=1}^m\lambda_i^2=mK_1/K_2$ everywhere.
Each summand is at most $K_1/K_2$, so $\lambda_i^2=K_1/K_2$ for
every $i$. Thus $f$ is an immersion with $f^*h=(K_1/K_2)g$.
Equation~\eqref{3.8} now gives $0\ge|\nabla df|^2$, so $f$ is
totally geodesic. For every $x\in M$ and every nonzero
$v\in T_x^{1,0}M$ the Gauss equation gives
\[
 K_1\le H_g(v)=\frac{K_1}{K_2}H_h(df_xv)
                \le\frac{K_1}{K_2}K_2=K_1 .
\]
Thus $g$ has constant holomorphic sectional curvature $K_1$, and
each local image branch has holomorphic sectional curvature $K_2$
in its induced metric.
\end{proof}

For the symmetric functions of the eigenvalues of $g^{-1}f^*h$,
Maclaurin's inequalities \cite{HLP} give
\[
 \left(\frac{S_r}{\binom mr}\right)^{1/r}\le\frac{S_1}{m},
 \qquad 2\le r\le m .
\]
If $S_1>0$, equality holds precisely when all eigenvalues are equal.

\begin{proof}[Proof of Theorem~\ref{symmetric}]
If $K_1=0$, Theorem~\ref{Ni1} makes $f$ constant. For $K_1<0$,
the same theorem gives $S_1\le mK_1/K_2$. Together with Maclaurin's
inequalities, this yields
\begin{equation}\label{4.2}
 S_r(g^{-1}f^*h)\le\binom mr(K_1/K_2)^r,\qquad 1\le r\le m .
\end{equation}
Equality for any $r$ at a point forces $S_1=mK_1/K_2$ there. Since
every eigenvalue is at most $K_1/K_2$, this gives full metric
equality at the point. Theorem~\ref{main3} gives the conclusion.
\end{proof}

Let $\omega_g,\omega_h$ be the fundamental forms of $g,h$.
Expanding in a diagonalizing frame at a point of $M$ gives
\begin{equation}\label{wedge}
 \frac{(f^*\omega_h)^r\wedge\omega_g^{m-r}}{\omega_g^m}
 =\frac{S_r(g^{-1}f^*h)}{\binom mr}.
\end{equation}

\begin{theorem}\label{mixed}
Under the hypotheses of Theorem~\ref{symmetric}, if $M$ is compact,
then
\begin{equation}\label{int}
 \int_M(f^*\omega_h)^r\wedge\omega_g^{m-r}
 \le (K_1/K_2)^r\int_M\omega_g^m,\qquad 1\le r\le m .
\end{equation}
If $K_1<0$, equality for one index implies that $f$ is a totally
geodesic homothetic immersion, $f^*h=(K_1/K_2)g$, and $g$ has
constant holomorphic sectional curvature $K_1$.
\end{theorem}

\begin{proof}
Integrating \eqref{wedge} and applying \eqref{4.2} gives \eqref{int}.
In the case of equality the nonnegative continuous difference between
the pointwise bound and the integrand vanishes everywhere. For $K_1<0$,
Theorem~\ref{symmetric} gives the assertion.
\end{proof}

\begin{remark}
Since the K\"ahler forms are closed, the integrals depend only on their
cohomology classes. For $r=1$, rigidity follows directly from equality
in the trace estimate.
\end{remark}

\begin{corollary}\label{3.7}
Let $M,N$ be compact $m$-dimensional K\"ahler manifolds satisfying
the hypotheses of Theorem~\ref{Ni1}, and let $f:M\to N$ be a
holomorphic map of positive degree. Then
\[
 \deg(f)\Vol(N,h)\le (K_1/K_2)^m\Vol(M,g).
\]
Equality implies that $f$ is a finite unramified covering and
$f^*h=(K_1/K_2)g$. If also $\deg(f)=1$, then $f$ is a
biholomorphic homothety.
\end{corollary}

\begin{proof}
Positive degree implies that $f$ is nonconstant, so Theorem~\ref{Ni1}
gives $K_1<0$. Since
$\int_M(f^*\omega_h)^m=\deg(f)\int_N\omega_h^m$, the inequality
follows from Theorem~\ref{mixed} with $r=m$. In the equality case
$df$ is invertible and $f$ is a local biholomorphism. Compactness
makes $f$ proper. Its image is open and closed in the connected
target, so $f$ is a finite covering.
\end{proof}

\begin{proof}[Proof of Corollary~\ref{1.8}]
As $K_1=K_2=-1$, applying Corollary~\ref{3.7} yields the volume
inequality and shows that equality forces $f$ to be an isometric
covering map. Conversely, if $f$ is a finite covering with
$f^*\omega_h=\omega_g$, then the degree formula
$\int_M(f^*\omega_h)^m=\deg(f)\int_N\omega_h^m$ gives equality in
the volume inequality.
\end{proof}

\subsection{A uniform gap on a compact source}
The argument leading to \eqref{3.8} retains a term involving the scalar
curvature of the source. On a compact manifold this term can give a
strict improvement of the trace bound, uniform over all target maps.

\revnote{The former Proposition 4.5 repeated Proposition~\ref{ext:gap}. Its proof is given here.}
\begin{proof}[\chg{Proof of Proposition~\ref{ext:gap}}]
Write $u=\tr_g f^*h$ and $w=mK_1/K_2-u$. Let
$\lambda_1^2\ge\cdots\ge\lambda_m^2$ be the eigenvalues
of $g^{-1}f^*h$. Ni's estimate gives $0\le\lambda_i^2\le K_1/K_2$.
Choosing diagonalizing frames at $p\in M$ and $f(p)\in N$, put
\[
 A=\Scal(g)-\frac{m(m+1)}2K_1,\qquad
 Q=\frac{m+1}{2m}K_2 u^2
    -\sum_{i,j}\lambda_i^2\lambda_j^2 R_h(E_i,\bar E_i,E_j,\bar E_j),
\]
where the sum runs over the positive eigenvalues. By Lemma~\ref{scalar},
$A\ge0$ and $A$ is positive somewhere, since $H_g>K_1$ in at least
one tangent direction. Lemma~\ref{roy} gives $Q\ge0$, since the rank
is at most $m$. Substituting $u=mK_1/K_2-w$ in \eqref{2.5} gives
\[
 -\Delta w=|\nabla df|^2+\frac{K_1}{K_2}A+Q+(m+1)K_1w
 -\frac{m+1}{2m}K_2w^2
 -\sum_{i=1}^m\left(\frac{K_1}{K_2}-\lambda_i^2\right)
       \Ric_g(e_i,\bar e_i).
\]
As $M$ is compact, choose $C>0$ with $\Ric_g\le Cg$ and choose
$D>\max\{C-(m+1)K_1,(\max_M A)/m\}$. Since
$\sum_{i=1}^m(K_1/K_2-\lambda_i^2)=w$, we have
\[
 (\Delta-D)w\le-\frac{K_1}{K_2}A-|\nabla df|^2-Q
                 +\frac{m+1}{2m}K_2w^2
 \le-\frac{K_1}{K_2}A\le0 .
\]
Let $\phi$ solve
\[
 (\Delta-D)\phi=-A .
\]
\chg{The operator $-\Delta+D$ is invertible on the compact manifold
$M$, so $\phi$ exists and is smooth.}
Since $D>0$ and $A\ge0$ is positive somewhere, the strong minimum
principle gives $\min_M\phi>0$. As $(\Delta-D)\phi\ge-\max_M A$,
evaluation at a maximum of $\phi$ gives
$D\max_M\phi\le\max_M A<mD$. Note that
\[
 (\Delta-D)\left(w-\frac{K_1}{K_2}\phi\right)\le0 .
\]
Let $v=w-(K_1/K_2)\phi$ and suppose that $v$ achieves its minimum
at $p\in M$. Then
\[
 \chg{0\le\Delta v(p)\le Dv(p).}
\]
Thus $v\ge0$ on $M$. Take $\delta=(\min_M\phi)/m\in(0,1)$. Then
\[
 u=m\frac{K_1}{K_2}-w\le (m-\min_M\phi)\frac{K_1}{K_2}
  =m(1-\delta)\frac{K_1}{K_2}.
\]
The estimate for $S_r$ follows from Maclaurin's inequality
$S_r\le\binom mr(S_1/m)^r$.
\end{proof}

\subsection{A bound in terms of the rank}

\begin{proposition}\label{ext:rank}
Suppose $K_1<0$ in Theorem~\ref{Ni1}. Let $d>0$ be the maximal
rank of $df$. Then
\[
 S_r(g^{-1}f^*h)\le\binom dr\left(\frac{K_1}{K_2}\right)^r,
 \qquad 1\le r\le d .
\]
If $\Ric_g\ge\tfrac{d+1}{2}K_1 g$, equality at one point for any one
of these indices implies that $df$ is parallel of constant rank $d$
and $f^*h=(K_1/K_2)g$ on $(\ker df)^\perp$.
\end{proposition}

\begin{proof}
At each point complete the list of positive eigenvalues of
$g^{-1}f^*h$ by zeros to make a list of length $d$. By Ni's estimate,
each entry is at most $K_1/K_2$. The inequality follows by bounding
each of the $\binom dr$ products in $S_r(g^{-1}f^*h)$ by
$(K_1/K_2)^r$. Equality forces every entry to equal $K_1/K_2$,
since each occurs in at least one product. Thus
$\tr_g f^*h=dK_1/K_2$ at the point of equality. If
$\Ric_g\ge\tfrac{d+1}{2}K_1g$, we have equality in Royden's
estimate. The conclusion follows from Theorem~\ref{main2}.
\end{proof}
The following example indicates that the Ricci curvature assumption in Proposition \ref{ext:rank} is necessary. It also shows that the operator norm squared $\|df\|^2_0$ can obtain its estimated maximum but need not be a constant function. More equidimensional examples will be given in section 5.
\begin{example}\label{ex:projection}
Consider
\[
 f:(\mathbb B^2,g)\longrightarrow(\mathbb D,h),\qquad
 f(z_1,z_2)=z_1 ,
\]
where
\[
 g_{i\bar j}=\frac{\delta_{ij}}{1-|z|^2}
             +\frac{\bar z_i z_j}{(1-|z|^2)^2}
\]
and $h_{1\bar1}=(1-|w|^2)^{-2}$ are the Bergman metrics of
holomorphic sectional curvature $-2$ on the unit balls $\mathbb B^2$
and $\mathbb D$. The map $f$ has rank $d=1$ everywhere. Then
$S_1(g^{-1}f^*h)=\|df\|_0^2\le1$. Direct computation shows that the operator norm function
\[
 \|df\|_0^2=\frac{1-|z_1|^2-|z_2|^2}{1-|z_1|^2}.
\]
The equality  $\|df\|_0^2=S_1(g^{-1}f^*h)=1$ holds precisely on the disk
$z_2=0$, but $\|df\|_0^2$ is not constant and $df$ is not parallel on $\mathbb B^2$.
Here $\Ric_g=-3g$, whereas the Ricci hypothesis of the above
proposition for $d=1$ requires $\Ric_g\ge-2g$.
\end{example}

\subsection{Equality on a subball}
In the above example, a whole complex disk consists of points where
the equality $\|df\|_0^2=K_1/K_2$ holds. The following proposition describes all such disks and
their higher-dimensional counterparts on a complex hyperbolic ball.

\begin{proposition}\label{ext:ball}
Let $(M,g)$ be a complex hyperbolic ball of holomorphic sectional
curvature $K_1<0$. Let $f:(M,g)\to(N,h)$ be holomorphic with $(N,h)$
K\"ahler and $H_h\le K_2<0$. Let
\[
 c=K_1/K_2,\qquad E_p=\ker(cg-f^*h)_p\subset T_p^{1,0}M .
\]
Then $\|df\|_0^2(p)=c$ if and only if $E_p\ne0$. Assume $E_p\ne0$, there is a unique complete totally
geodesic complex subball $B_p\subset M$ through $p$ with
$T_p^{1,0}B_p=E_p$. Moreover, the restriction $f|_{B_p}$ is a totally
geodesic immersion with $(f|_{B_p})^*h=c\,g|_{B_p}$. For every
$q\in B_p$, $E_q=T_q^{1,0}B_p$. Consequently, the distinct subballs
$B_p$ partition the set $\{p\in M:E_p\ne0\}$.
\end{proposition}

\begin{proof} We know $\|df\|_0^2(p)\leq c$ and $f^*h\leq c g$ by Theorem \ref{Ni1}.  So $\|df\|_0^2(p)=c$ is equivalent to $E_p\ne0$. Fix $p\in M$ with $E_p\ne0$. Using holomorphic isometry, we may identify $p$ with the origin in the complex hyperbolic ball $\mathbb B^n$. Then every complex linear
subspace $V\subset T_p^{1,0}M$ determines a unique complete totally
geodesic complex subball through $p$, namely the intersection of the
ball with the corresponding complex linear subspace. Let $B_p$ be
the subball determined by $E_p$. Then $T_p^{1,0}B_p=E_p$. The
induced metric on $B_p$ has holomorphic sectional curvature $K_1$ and is complete.
 Since
$E_p=\ker(cg-f^*h)_p$, we have $
(f|_{B_p})^*h=c\,g|_{B_p}$  at $p\in M$. 
Theorem~\ref{main3} gives
\[
(f|_{B_p})^*h=c\,g|_{B_p}
\]
on all of $B_p$, and $f|_{B_p}$ is a totally geodesic immersion.

Fix $q\in B_p$. The nonnegative Hermitian form $cg-f^*h$ vanishes
on every vector tangent to $B_p$, so $T_q^{1,0}B_p\subset E_q$.
In the ball model centered at $q$ this inclusion gives
$B_p\subset B_q$. In particular $p\in B_q$, so the same argument
at $p$ gives $B_q\subset B_p$. The two balls coincide, and the
assertion about the partition follows.
\end{proof}

\revnote{The second proof of the former Proposition 4.8 has been omitted.}

\section{Examples}\label{sec:examples}

The first example shows the role of the K\"ahler condition on the
source in Theorem~\ref{main3}.

\begin{example}\label{ex:hermitian}
On the unit ball $\mathbb B^n\subset\mathbb C^n$, $n\ge2$, take the
Bergman metric $h=(h_{i\bar j})$ in the normalization
\[
 h_{i\bar j}=\frac{\delta_{ij}}{1-|z|^2}
              +\frac{\bar z_i z_j}{(1-|z|^2)^2}.
\]
Then $H_h\equiv-2$. For a fixed $\varepsilon>0$, define $g=h+S$, where
\[
 S_{i\bar j}=\varepsilon\bigl(|z|^2\delta_{ij}-\bar z_i z_j\bigr).
\]
Since $S\ge0$, we have $g\ge h$, and $g$ is a complete Hermitian
metric. Its fundamental form is $\omega_g=\omega_h+\alpha_S$, where
\[
 \alpha_S=\sqrt{-1}\,\varepsilon
 \left(|z|^2\sum_i dz_i\wedge d\bar z_i
       -\sum_{i,j}\bar z_i z_j\,dz_i\wedge d\bar z_j\right).
\]
\begin{changed}
Differentiation gives
\[
 \partial\alpha_S=2\sqrt{-1}\,\varepsilon
 \left(\sum_i\bar z_i\,dz_i\right)\wedge
 \left(\sum_j dz_j\wedge d\bar z_j\right).
\]\end{changed}
 At \(z=(t,0,\ldots,0)\), \(t\ne0\), the coefficient of
\(dz_1\wedge dz_2\wedge d\bar z_2\) is \(2\sqrt{-1}\,\varepsilon\bar t\).
Unitary invariance therefore gives \(d\omega_g\ne0\) at every
nonzero point. Then $g$ is a non-K\"ahler metric. Fix \(z\in\mathbb B^n\) and a nonzero
vector \(v\in T_z^{1,0}\mathbb B^n\). Since \(h\) and \(S\) are invariant
under unitary changes of coordinates, we may take \(e_1=\partial/\partial z_1\)
to be the Euclidean unit vector in the direction of \(v\). Then
\[
 h_{1\bar1}=\frac{1-|z|^2+|z_1|^2}{(1-|z|^2)^2},\qquad
 S_{1\bar1}=\varepsilon(|z|^2-|z_1|^2),\qquad
 g_{1\bar1}=h_{1\bar1}+S_{1\bar1},
\]
and it suffices to compute \(R^g_{1\bar1 1\bar1}\). With the convention
\(H_h\equiv-2\), the Chern curvature components are
\begin{equation}\label{eq:chern-components}
 R^g_{i\bar j k\bar l}=-\partial_i\partial_{\bar j}g_{k\bar l}
 +\sum_{p,q=1}^n g^{p\bar q}\partial_i g_{k\bar q}
                  \partial_{\bar j}g_{p\bar l}.
\end{equation}
For every \(q\), direct differentiation gives
\[
 \partial_1 S_{1\bar q}=\varepsilon\partial_1
   \big(|z|^2\delta_{1q}-\bar z_1 z_q\big)=0,\qquad
 \partial_1 h_{1\bar q}=\frac{2\bar z_1}{1-|z|^2}h_{1\bar q}.
\]
In particular, \(\partial_{\bar1}\partial_1 S_{1\bar1}=0\) and
\(\partial_1 h_{1\bar q}=\partial_1 g_{1\bar q}\).
Subtracting the curvature formulas for \(g\) and \(h\), we obtain
\[
 R^g_{1\bar1 1\bar1}-R^h_{1\bar1 1\bar1}
 =-\frac{4|z_1|^2}{(1-|z|^2)^2}
    \sum_{p,q=1}^n(h^{p\bar q}-g^{p\bar q})h_{1\bar q}h_{p\bar1}.
\]
Write \(h,g,S\) for their coefficient matrices in the given coordinates.
Set \(A=\sum_{p,q=1}^n(h^{p\bar q}-g^{p\bar q})h_{1\bar q}h_{p\bar1}\),
the \((1,\bar1)\)-entry of \(h-hg^{-1}h=hg^{-1}S\). Let
\(Z=z^*z\) be the matrix with \((i,j)\)-th entry \(\bar z_i z_j\).
Since \(Z^2=|z|^2 Z\) and \(S=\varepsilon(|z|^2 I-Z)\), we have
\[
 ZS=0,\qquad S^2=\varepsilon|z|^2 S .
\]
Using \(h=I/(1-|z|^2)+Z/(1-|z|^2)^2\) and \(g=h+S\), we obtain
\[
 hS=\frac{1}{1-|z|^2}S,\qquad
 gS=\left(\frac{1}{1-|z|^2}+\varepsilon|z|^2\right)S .
\]
Thus
\[
 g^{-1}S=\frac{1-|z|^2}{1+\varepsilon|z|^2(1-|z|^2)}S,\qquad
 hg^{-1}S=\frac{S}{1+\varepsilon|z|^2(1-|z|^2)} .
\]
Taking the \((1,\bar1)\)-entry yields
\[
 A=\frac{S_{1\bar1}}{1+\varepsilon|z|^2(1-|z|^2)} .
\]
Since \(R^h_{1\bar1 1\bar1}=-2h_{1\bar1}^2\), it follows that
\[
 H_g(v)=\frac{R^g_{1\bar1 1\bar1}}{g_{1\bar1}^2}
 =\frac{-2h_{1\bar1}^2}{(h_{1\bar1}+S_{1\bar1})^2}
 -\frac{4|z_1|^2 A}{(1-|z|^2)^2(h_{1\bar1}+S_{1\bar1})^2}.
\]
Note that \(0\le A\le S_{1\bar1}\). Consequently,
\begin{align*}
 H_g(v)&=-2+\frac{2S_{1\bar1}^2}{(h_{1\bar1}+S_{1\bar1})^2}
    +\frac{4h_{1\bar1}S_{1\bar1}}{(h_{1\bar1}+S_{1\bar1})^2}
    -\frac{4|z_1|^2 A}{(1-|z|^2)^2(h_{1\bar1}+S_{1\bar1})^2}\\
 &\ge-2+\frac{2S_{1\bar1}^2}{(h_{1\bar1}+S_{1\bar1})^2}
    +\frac{4S_{1\bar1}}{(h_{1\bar1}+S_{1\bar1})^2}
      \left(h_{1\bar1}-\frac{|z_1|^2}{(1-|z|^2)^2}\right)\\
 &=-2+\frac{2S_{1\bar1}^2}{(h_{1\bar1}+S_{1\bar1})^2}
    +\frac{4S_{1\bar1}}{(h_{1\bar1}+S_{1\bar1})^2(1-|z|^2)} .
\end{align*}
Since \(S_{1\bar1}\ge0\), this shows that \(H_g\ge-2\), with equality
precisely when \(S_{1\bar1}=0\).

Let \(f:(\mathbb B^n,g)\to(\mathbb B^n,h)\) be the identity. We have
\(f^*h=h\le g\), with equality at the origin since \(S(0)=0\). For Schwarz lemma of Ni type in non-K\"ahler setting, we need to verify that the Chern torsion and curvature of the source manifold are bounded \cite{CN}.
Fix \(p\in\mathbb B^n\), choose an automorphism \(\phi\) of
\(\mathbb B^n\) with \(\phi(0)=p\), and write
\[
 G=\phi^*g=h+\phi^*S
\]
as \(\phi^*h=h\). To show that the Chern torsion and curvature of \(G\)
are bounded, we estimate the derivatives
of \(G\) up to order two and \(G^{-1}\) at the origin.
Write \(\phi=(\phi^1,\ldots,\phi^n)\). Since \(|\phi^a|\le1\) on
\(\mathbb B^n\), the Cauchy estimates on a fixed polydisk centered at
the origin in \(\mathbb B^n\) give uniform bounds for all derivatives
of \(\phi^a\) of orders one through three at \(0\). In coordinates,
\[
 (\phi^*S)_{i\bar j}=\sum_{a,b=1}^n S_{a\bar b}(\phi)\,
           \partial_i\phi^a\,\overline{\partial_j\phi^b}.
\]
The coefficients \(S_{a\bar b}\) and their derivatives through order
two are bounded on the unit ball. Differentiation thus gives uniform
bounds at the origin for \((\phi^*S)_{i\bar j}\) and their derivatives
through order two. Moreover \(S\ge0\) gives \(G(0)\ge h(0)=I\), so
\(G^{-1}(0)\le I\). The components of the Chern torsion of \(G\) are
\[
 T^k_{ij}=G^{k\bar l}(\partial_iG_{j\bar l}-\partial_jG_{i\bar l}),
\]
and those of the Chern curvature are given by \eqref{eq:chern-components}.
Thus all these components are uniformly bounded at \(0\), and their \(G\)-norms
are uniformly bounded as well. Finally,
\(\phi:(\mathbb B^n,G)\to(\mathbb B^n,g)\) is a holomorphic isometry,
so the Chern torsion and curvature of \(g\) are uniformly bounded in
the \(g\)-norm.

\begin{changed}
For \(z\ne0\), the form \(S_z\) is semipositive of rank \(n-1\).
Indeed, \(S_z(v,\bar v)=\varepsilon(|z|^2|v|^2-|\langle v,z\rangle|^2)\)
vanishes precisely on the complex line \(\mathbb Cz\).
Thus \(f^*h=g\) as tensors only at the origin, although
\(\|df_z\|_0=1\) at every point.
\end{changed}
\end{example}

Example \ref{ex:projection} shows that even for a K\"ahler source, equality for the operator norm at one
point need not propagate to the whole source. The following provides an equidimensional example.

\begin{example}\label{ex:operator}
Let $M=N=\mathbb B^2\subset\mathbb C^2$ carry the Bergman metric
\[
 g_{i\bar j}=h_{i\bar j}
     =\frac{(1-|z|^2)\delta_{ij}+\bar z_i z_j}{(1-|z|^2)^2}
\]
of holomorphic sectional curvature $-2$. Consider the map
\[
 f(z_1,z_2)=(z_1,z_2^2/2).
\]
Since $|f(z)|^2=|z_1|^2+|z_2|^4/4\le |z_1|^2+|z_2|^2<1$,
this is a holomorphic self-map of the ball. By Theorem~\ref{Ni1},
$f^*h\le g$. At the origin the metric is Euclidean and
$df_{(0,0)}=\operatorname{diag}(1,0)$, so $\|df\|_0((0,0))=1$.
Indeed, $f$ fixes the disk $z_2=0$ pointwise and attains equality
in the tangent direction of this disk, as in Proposition~\ref{ext:ball}.

At $(0,t)$, $0<|t|<1$, the metric is diagonal, with entries
\[
 g_{1\bar1}(0,t)=\frac1{1-|t|^2},\qquad
 g_{2\bar2}(0,t)=\frac1{(1-|t|^2)^2}.
\]
At the image point $f(0,t)=(0,t^2/2)$ these entries are
$(1-|t|^4/4)^{-1}$ and $(1-|t|^4/4)^{-2}$, respectively. Since
$df_{(0,t)}=\operatorname{diag}(1,t)$, for a unit tangent vector
$v=a\,\partial_{z_1}+b\,\partial_{z_2}$ we have
\[
 1=\frac{|a|^2}{1-|t|^2}+\frac{|b|^2}{(1-|t|^2)^2},\qquad
 |df(v)|^2=\frac{|a|^2}{1-|t|^4/4}
          +\frac{|t|^2|b|^2}{(1-|t|^4/4)^2}.
\]
The squared singular values are $q$ and $|t|^2 q^2$, where
$q=(1-|t|^2)/(1-|t|^4/4)$. Thus $\|df\|_0^2((0,t))=q<1$.
\end{example}

The local image in Theorems~\ref{main} and~\ref{main2} is an
embedded submanifold. Different branches of a totally geodesic
immersion can meet in a quotient.

\begin{example}\label{ex:branches}
Consider the automorphism of $\mathbb B^2$ given by
\[
 \gamma(z,w)=\left(\frac{z+3/5}{1+3z/5},
                    \frac{4w/5}{1+3z/5}\right).
\]
Its first component is a hyperbolic translation of the disk, so
$\langle\gamma\rangle$ acts freely and properly discontinuously on
the ball. Let $p=(0,1/2)$. Then $\gamma p=(3/5,2/5)$ and
$\gamma^2p=(15/17,4/17)$. The complex affine line through $p$ and
$\gamma p$ has equation $w=1/2-z/6$. Its intersection $D$ with
the ball is a complete totally geodesic disk. Since $\gamma^2p$
lies off this line, $D$ and $\gamma D$ have distinct tangent lines
at $\gamma p$. Thus the totally geodesic isometric immersion
$D\to\mathbb B^2/\langle\gamma\rangle$ has two branches at the
common image of $p$ and $\gamma p$.
\end{example}

\section{Applications of the Schwarz estimates}\label{sec:applications}

In this section, we integrate the Schwarz calculation to give an intersection
inequality with a correction from the divisorial zeros of the maximal minors of
the differential. Then we apply it to study maps into Siegel space.

\subsection{The divisor of maximal minors and intersection inequality}\label{sec:divisor}
Let $f:(M,g)\to(N,h)$ be a holomorphic map between two K\"ahler manifolds
with maximal complex rank $d>0$. The $d$-th exterior power
$s=\bigwedge^d df$ is a holomorphic section of
$\operatorname{Hom}(\bigwedge^dT^{1,0}M,f^*\bigwedge^dT^{1,0}N)$.
In local holomorphic frames, it has the $d$-minors of the Jacobian matrix of
$df$ as components. These components generate an ideal sheaf of $\mathcal O_M$
which is independent of holomorphic frames. Its order along a prime divisor is
well defined. Let $R_d$ be the effective divisor determined by these orders.
It is called the divisor of maximal minors of $f$. When $m=n=d$, it is the
ramification divisor (see \cite{GH,Hartshorne}).
Denote by $\omega_g,\omega_h$ the K\"ahler forms of $g,h$. Now we prove
Theorem~\ref{thm:divisor}.

\begin{proof}[Proof of Theorem~\ref{thm:divisor}]
Fix a K\"ahler form $\omega_*$ on $M$. Nefness makes
$2\pi c_1(K_M)+\varepsilon[\omega_*]$ a K\"ahler class for each
$\varepsilon>0$. By a standard application of the Aubin--Yau theorem
\chg{\cite{Aubin,YauCalabi}} (see \cite{WuYau}), there exists a metric
$\omega_\varepsilon$ in this class with
$\Ric(\omega_\varepsilon)=-\omega_\varepsilon+\varepsilon\omega_*$.
So $\Ric(\omega_\varepsilon)>-\omega_\varepsilon$.
\chg{In the calculation below, let $\omega$ be any K\"ahler form on $M$
with $\Ric(\omega)\ge-\omega$, and write $g_\omega$ for its metric.}
Since $H_h\le K_2<0$, by Royden's Schwarz lemma,
\[
 u=\tr_{\chg{g_\omega}} f^*h\le - \frac{2d}{(d+1)K_2}
 =\chg{d c_d}.
\]
Let $U$ be the locus where $df$ has rank $d$. Fix $p\in U$ and choose
diagonalizing frames at $p$ and $f(p)$ with singular values
$\lambda_1\ge\cdots\ge\lambda_d>0$. Then
$u=\lambda_1^2+\cdots+\lambda_d^2$ and we have
\[
 |s|^2=\big|\textstyle\bigwedge^d df\big|^2
 =\lambda_1^2\cdots\lambda_d^2
 \le (u/d)^d\le\chg{c_d^d}.
\]
The function $|s|^2$ is continuous on $M$ and vanishes on $M\setminus U$.
\chg{Put $v=|s|^{2/d}/c_d$. Thus $0\le v\le1$ on $M$.}
At $p$, the Bochner formula for a holomorphic section (see, e.g., \cite{YZ}) gives
\begin{equation}\label{eq:minor-log}
 \Delta_\omega\log|s|^2=\sum_{i=1}^d\Ric_\omega(e_i,\bar e_i)
   -\sum_{i,j=1}^d\lambda_i^2 B_{ij}+\mathcal E,\qquad
 \mathcal E=\frac{|(\nabla' s)^\perp|^2}{|s|^2}\ge0 ,
\end{equation}
where $B_{ij}=R_h(E_i,\bar E_i,E_j,\bar E_j)$ is the bisectional curvature
of $h$ and $\perp$ denotes projection off the line spanned by $s$. By
K\"ahler symmetry, $B_{ij}=B_{ji}$. Since $B_{ij}\le0$,
\[
 \sum_{i,j}(\lambda_i^2-\lambda_i\lambda_j) B_{ij}
  =\frac12\sum_{i,j}(\lambda_i-\lambda_j)^2 B_{ij}\le0.
\]
Lemma~\ref{roy} \chg{with squared weights $\lambda_i$}
and the arithmetic--geometric mean inequality give
\begin{equation}\label{eq:minor-mixed}
 \sum_{i,j}\lambda_i^2 B_{ij}
 \le\sum_{i,j}\lambda_i\lambda_j B_{ij}
 \le\chg{-\frac{1}{d c_d}\Big(\sum_i\lambda_i\Big)^2}
 \le\chg{-\frac{d}{c_d}(\lambda_1\cdots\lambda_d)^{2/d}=-dv}.
\end{equation}
We next integrate \eqref{eq:minor-log} across the zero set of $s$.
Principalization of a coherent ideal on a complex manifold \cite{BM}
gives a proper modification $\pi:\widetilde M\to M$, an isomorphism over
$U$, on which the ideal of the components of $s$ is the ideal of a
divisor $D$. Locally write $\pi^*s=t\,s_0$, where $t$ is an equation of
$D$ and $s_0$ is nowhere zero. The form $\beta=i\partial\bar\partial
\log|s_0|^2$ is smooth and the local forms agree on overlaps.
Poincar\'e--Lelong on $\widetilde M$ \chg{and pushforward by $\pi$}
give (see \chg{\cite{GH}})
\begin{equation}\label{eq:minor-current}
 i\partial\bar\partial\log|s|^2=2\pi[R_d]+\pi_*\beta
 \quad\text{on }M .
\end{equation}
Indeed, $\log|s|^2$ is locally integrable, and the pushforward of $[D]$
is $[R_d]$. Each component of $D$ mapping into codimension at least two
has zero pushforward as a $(1,1)$-current. The smooth signed measure
$\beta\wedge\pi^*\omega^{m-1}$ gives zero mass to
$\widetilde M\setminus\pi^{-1}(U)$. Its pushforward therefore has the
density computed on $U$ and is integrable there. Since
$m\,i\partial\bar\partial \varphi\wedge\omega^{m-1}
=(\Delta_\omega \varphi)\omega^m$ for a smooth function $\varphi$, from
\eqref{eq:minor-current} and Stokes' theorem we have
\[
 0=2\pi m\int_{R_d}\omega^{m-1}
        +\int_U\Delta_\omega\log|s|^2\,\omega^m.
\]
So we have
\begin{equation}\label{eq:minor-integral}
\begin{aligned}
 -\frac{2\pi m}{d}\int_{R_d}\omega^{m-1}
 &=\frac1d\int_U\left(\sum_{i=1}^d\Ric_\omega(e_i,\bar e_i)
           -\sum_{i,j=1}^d\lambda_i^2 B_{ij}+\mathcal E\right)\omega^m\\
 &\ge\chg{\int_M(-1+v)\,\omega^m}\\
 &\ge\chg{\int_M(-1+v^d)\,\omega^m},
\end{aligned}
\end{equation}
\chg{where the last inequality uses $0\le v\le1$.} Also, at $p$ we have
\[
 \chg{v^d}\omega^m=\chg{c_d^{-d}}\binom md
                      (f^*\omega_h)^d\wedge\omega^{m-d}.
\]
Putting this into \eqref{eq:minor-integral}, we get
\[
 \int_M\omega^m\ge\frac{2\pi m}{d}\int_{R_d}\omega^{m-1}
     +\chg{c_d^{-d}}\binom md\int_M(f^*\omega_h)^d\wedge\omega^{m-d}.
\]
\chg{Take $\omega=\omega_\varepsilon$, divide by $(2\pi)^m$, and let
$\varepsilon\to0$. The three integrals are intersection numbers and
$[\omega_\varepsilon]\to2\pi c_1(K_M)$.} We obtain
\[
 K_M^m\ge\chg{c_d^{-d}}\binom md
    \left[\frac{f^*\omega_h}{2\pi}\right]^d\cdot K_M^{m-d}
      +\frac md R_d\cdot K_M^{m-1}.
\]
If $\Ric(\omega)=-\omega$ for a smooth K\"ahler metric on $M$, its class
is already $2\pi c_1(K_M)$, so we do not need the approximation step.
\begin{changed}
For $d\ge2$, equality in \eqref{ext:minors-bound} implies equality in
\eqref{eq:minor-integral}, and hence $\int_M(v-v^d)\omega^m=0$.
The integrand is continuous and nonnegative, so $v$ takes values in
$\{0,1\}$. It is positive on $U$, and $M$ is connected. Thus $v=1$
everywhere, $df$ has constant rank $d$, and equality in the
arithmetic--geometric mean inequality gives
$\lambda_1^2=\cdots=\lambda_d^2=c_d$ and $u=d c_d$.
Equation~\eqref{2.5} and Lemma~\ref{roy} now give
\[
 0=\Delta_\omega u\ge |\nabla df|^2-u+\frac{u^2}{d c_d}
       =|\nabla df|^2.
\]
Consequently \(df\) is parallel for \(g_\omega,h\), and
\(f^*h=c_d g_\omega(P\,\cdot,P\,\cdot)\), where \(P\) is the
\(g_\omega\)-orthogonal projection onto \((\ker df)^\perp\).
\end{changed}
\end{proof}

When $m=n=d=1$, for example, if $f:C\to C'$ is a branched covering of
compact hyperbolic curves and $C'$ has curvature $-\kappa$, then
$2\pi c_1(K_{C'})=\chg{\kappa[\omega_h]}$. The inequality is an
equality by the Riemann--Hurwitz formula.

\begin{changed}
The coefficient in \eqref{ext:minors-bound} is attained in every dimension.
Let $M$ be a compact ball quotient of dimension $d=m\ge2$ with
$\Ric(\omega_0)=-\omega_0$. For the identity map into
$(M,t\omega_0)$, $t>0$, the target has constant holomorphic sectional
curvature $K_2=-2/((d+1)t)$. Hence $c_d=t$, $R_d=0$, and
$[f^*(t\omega_0)]/(2\pi)=t c_1(K_M)$. Both sides of
\eqref{ext:minors-bound} equal $K_M^m$.
\end{changed}

\subsection{Maps into Siegel space}\label{sec:siegel}
In its bounded realization the Siegel space is the Hermitian symmetric domain
\[
 \mathfrak H_g=\{W\in\operatorname{Sym}_g(\mathbb C):I_g-WW^*>0\}
\]
(see \cite{Helgason,Mok,Z}). We use the invariant metric $h$ with K\"ahler form
\[
 \omega_0=\chg{-2i\partial\bar\partial}\log\det(I_g-WW^*).
\]
\begin{changed}
Put $X=\sqrt2\,W$. In these coordinates the potential has Taylor expansion
\[
 \tr(XX^*)+\tfrac14\tr\big((XX^*)^2\big)+O(|X|^6).
\]
Thus a tangent vector $v$ at the origin is represented by the symmetric
matrix $A=dX(v)$, with squared norm $\tr(AA^*)$. The first derivatives of
the metric vanish there. Taking the negative fourth derivative of the
potential in the directions $A,\bar A,B,\bar B$ gives
\[
 R_h(A,\bar A,B,\bar B)
 =-\tfrac12\{\tr(AA^*BB^*)+\tr(A^*AB^*B)\}.
\]
\end{changed}
The two traces agree by transposition and cyclic permutation, since $A$
and $B$ are symmetric. Thus
\begin{equation}\label{ext:siegel-curvature}
 R_h(A,\bar A,B,\bar B)=-\tr(AA^*BB^*).
\end{equation}
For $P=AA^*$ with $A\ne0$, this gives
$H_h(A)=-\tr(P^2)/(\tr P)^2$. Hence $-1\le H_h\le-1/g$.
Rank-one directions have curvature $-1$. The upper bound $-1/g$ is
attained exactly when $P=(\tr P/g)I_g$.

The real symplectic group acts transitively on $\mathfrak H_g$ by
holomorphic isometries. The Siegel modular variety is the quotient
$\mathcal A_g=\operatorname{Sp}(2g,\mathbb Z)\backslash\mathfrak H_g$.
Let $\Gamma(\ell)$ be the kernel of reduction
$\operatorname{Sp}(2g,\mathbb Z)\to
 \chg{\operatorname{Sp}(2g,\mathbb Z/\ell\mathbb Z)}$.
For \chg{$\ell\ge3$} the quotient
$\mathcal A_g[\ell]=\Gamma(\ell)\backslash\mathfrak H_g$ is smooth
and finite over $\mathcal A_g$. We write $\lambda$ for the determinant
of its Hodge bundle.

\begin{corollary}\label{ext:siegel-disk}
In Proposition~\ref{ext:ball}, take $N=\mathfrak H_g$ with the metric
$\omega_0$ \chg{and $K_2=-1/g$}. Then each $B_p$ is a disk. Up to an
isometry of $\mathfrak H_g$, \chg{$f(B_p)$} lies in the diagonal disk
$\{zI_g:|z|<1\}$.
\end{corollary}

\begin{proof}
Move $f(p)$ to the origin by an isometry. By
Proposition~\ref{ext:ball}, $f|_{B_p}$ is a totally geodesic
homothetic immersion. \chg{Its induced metric has holomorphic sectional curvature
$K_1/c=-1/g$, so the Gauss equation gives
$H_h(A)=-1/g$ for every nonzero $A$ in
$V=df_p(T_p^{1,0}B_p)$.}
\begin{changed}
Take $0\ne A\in V$. Since $AA^*=(\tr(AA^*)/g)I_g$, all its singular
values coincide. Takagi factorization writes $A=aUU^t$ with $a>0$
and $U$ unitary. A unitary congruence, which is an isometry fixing
the origin, therefore puts $I_g$ in $V$. For $B\in V$ orthogonal to
$I_g$ we have $\tr B=0$. Applying the curvature equality criterion
to $I_g+tB$ for $t\in\mathbb C$ gives
\[
 (I_g+tB)(I_g+tB)^*
   =\left(1+\frac{|t|^2}{g}\tr(BB^*)\right)I_g.
\]
The coefficient of $t$ on the left is $B$ and on the right is zero.
Thus $V=\mathbb C I_g$ and $B_p$ has complex dimension one.
\end{changed}
The diagonal disk is the common fixed set of the isometries
$W\mapsto QWQ^t$, $Q\in O(g)$. Geodesics starting at the origin
tangent to $\mathbb C I_g$ stay in this disk by uniqueness.
\chg{Every point of the complete subball $B_p$ can be joined to $p$
by a geodesic in $B_p$, and its image under $f$ is a geodesic.}
\end{proof}

\begin{proof}[Proof of Corollary~\ref{cor:siegel-minors}]
In upper half-space coordinates $Z$, a potential of $\omega_0$ is
$-2\log\det\operatorname{Im}Z$. The standard frame of the Hodge
determinant has squared norm proportional to $\det\operatorname{Im}Z$.
Its first Chern form is therefore $\omega_0/(4\pi)$, whence
$[f^*\omega_0]=4\pi c_1(f^*\lambda)$.

At $f(p)$ choose an orthonormal frame $A_1,\ldots,A_k$ of the image
of $df_p$ in centered Siegel coordinates, with $k\le d$.
Put $P_i=A_iA_i^*$, so $\tr P_i=1$. By
\eqref{ext:siegel-curvature}, $B_{ij}=R_h(A_i,\bar A_i,A_j,\bar A_j)
=-\tr(P_iP_j)\le0$.
\begin{changed}
For $y_i\ge0$ put $S_y=\sum_i y_iP_i$. Its eigenvalues give
\[
 \sum_{i,j}y_i y_j B_{ij}=-\tr(S_y^2)
 \le-\frac{(\tr S_y)^2}{g}=-\frac1g\Big(\sum_i y_i\Big)^2 .
\]
Every nonzero image matrix $A$ has rank at most $r$, so
$\tr((AA^*)^2)\ge(\tr(AA^*))^2/r$ and $H_h(A)\le-1/r$.
Lemma~\ref{roy}, with weights $\sqrt{y_i}$, bounds the same sum by
$-(k+1)(\sum_i y_i)^2/(2kr)$ for $k\ge1$. Zero weights follow
by continuity. Since $k\le d$, combining the two estimates gives
\[
 \sum_{i,j}y_i y_j B_{ij}
 \le-\max\!\left\{\frac1g,\frac{d+1}{2dr}\right\}
       \Big(\sum_i y_i\Big)^2
 =-\frac1T\Big(\sum_i y_i\Big)^2 .
\]
The estimate is trivial at a point of rank zero.

To use this bound in the proof of Theorem~\ref{thm:divisor},
take a source form $\omega$ with $\Ric(\omega)\ge-\omega$ and denote the
positive singular values of $df$ by $\lambda_i$. In \eqref{2.5} the choice
$y_i=\lambda_i^2$ gives $\Delta_\omega u\ge-u+u^2/T$, where
$u=\tr_{g_\omega} f^*h$. At a maximum on the compact source we obtain
$u\le T$. On the rank-$d$ locus, use $y_i=\lambda_i$ and $B_{ij}\le0$
as in \eqref{eq:minor-mixed}. This gives
\[
 \sum_{i,j}\lambda_i^2 B_{ij}
 \le-\frac1T\Big(\sum_i\lambda_i\Big)^2
 \le-\frac{d^2}{T}\big|\textstyle\bigwedge^d df\big|^{2/d}.
\]
Thus \eqref{eq:minor-integral} and the nef limit apply with $c_d$
replaced by $T/d$. Substitution of
$[f^*\omega_0]/(2\pi)=2c_1(f^*\lambda)$ gives
\eqref{ext:siegel-intersection}.
\end{changed}
\end{proof}

For a compact curve $C$, one has $m=d=1$ and $T=r$. Formula
\eqref{ext:siegel-intersection} becomes
\[
 2\deg(f^*\lambda)\le r\bigl(\deg K_C-\deg R_1\bigr).
\]
With $r$ the generic matrix rank this is the compact case of the
ramification inequality for period maps in \chg{\cite[Theorem~B]{SchwarzDefects}}.

\subsection{The trace on a complete source of finite volume}\label{sec:finite}

We consider the trace of the pullback of the Siegel metric on a
complete source of finite volume.

\begin{proposition}\label{ext:finite-volume}
Let \(f:(M,g)\to(\mathcal A_g[\ell],h)\), \(\ell\ge3\), be a nonconstant
holomorphic map from a complete K\"ahler manifold of finite
volume and complex dimension \(m\). Let $d=\max_{p\in M} rank_{\mathbb C} df_p$. Suppose \(\Ric(\omega_g)=-\omega_g\)
and give the target the Siegel metric.
Suppose every
symmetric matrix in each image tangent space has matrix rank at most
\(r\), where \(1\le r\le g\). Put \(\omega=\omega_g\),
\(u=\|df\|^2\), \(F=|\nabla df|^2\), and \(T=\min\{2dr/(d+1),g\}\).
In diagonalizing frames, let \(A_i\) denote the orthonormal image
matrices corresponding to the positive singular values \(\lambda_i\)
and put \(S=\sum_i\lambda_i^2 A_iA_i^*\).
Then 
$$u\le T$$on \(M\) and
\begin{equation}\label{ext:finite-identity}
 \int_M (T-u)\,\omega^m
 =
 \int_M\left\{\frac{(T-u)^2}{T}
       + F+\left(\tr(S^2)-\frac{u^2}{T}\right)\right\}\omega^m .
\end{equation}
Each summand on the right is nonnegative. If \(u=T\) at a point, then
\(u\equiv T\) and \(f\) is totally geodesic.
\end{proposition}

\begin{proof}
\chg{We have \(S\ge0\) and \(\tr S=u\). By the weighted curvature
bound in the proof of Corollary~\ref{cor:siegel-minors} with
\(y_i=\lambda_i^2\), we have \(\tr(S^2)\ge u^2/T\) at every point,
including points of lower rank.} By \eqref{2.5} and
\eqref{ext:siegel-curvature},
\begin{equation}\label{eq:complete-trace}
 \Delta u=F-u+\tr(S^2)\ \ge\ -u+u^2/T .
\end{equation}
With (\ref{eq:complete-trace}), the estimate for $u$ is the same as Royden’s maximum-principle argument \cite{RO1}. We sketch the proof for readers' convenience. First fix \(p\in M\) with \(u(p)>0\). With
\(\rho(x)=\operatorname{dist}(p,x)\), put
\(\psi=(1-\rho^2/R^2)^2\) on the closed ball of radius \(R\).
Completeness makes this ball compact. At an interior maximum of
\(\psi u>0\) where \(\rho^2\) is smooth, the first and second
derivative tests give
\[
 \frac{\psi u}{T}\ \le\
 \psi-\Delta\psi+\frac{2|\partial\psi|_\omega^2}{\psi}.
\]
Indeed, \(\partial u=-(u/\psi)\partial\psi\) there. Laplacian
comparison gives \(\Delta\rho^2\le C(1+\rho)\), and
\(|\partial\rho^2|^2\le C\rho^2\). Substitution gives an upper
bound \(1+C'(R^{-1}+R^{-2})\) for the right side. At a cut point,
move \(p\) a distance \(\varepsilon\) down a minimizing segment
to the maximum point, and replace \(\rho\) by the distance from
the new base point plus \(\varepsilon\). This upper support for
\(\rho\) gives a lower support for \(\psi u\) touching it at the
maximum. The same estimate follows on letting \(\varepsilon\) tend
to zero. Since \(\psi(p)=1\), passage to the limit \(R\to\infty\)
proves \(u(p)\le T\). At a zero of \(df\) the bound holds directly.

To integrate \eqref{eq:complete-trace}, choose compactly
supported Lipschitz functions \(0\le\chi_R\le1\), equal to one
on the ball of radius \(R\), vanishing outside the ball of radius
\(2R\), with \(|d\chi_R|\le C/R\). Metric compatibility gives
\(|du|\le C\sqrt{uF}\). Multiply \eqref{eq:complete-trace}, in its
equality form, by \(\chi_R^2\) and integrate by parts. Since
\(\tr(S^2)\ge0\), Cauchy--Schwarz gives
\[
 \int_M\chi_R^2F\,\omega^m
 \le T\int_M\omega^m+
 C\left(\int_M\chi_R^2 F\,\omega^m\right)^{1/2}
  \left(\int_M|d\chi_R|^2\,\omega^m\right)^{1/2}.
\]
Finite volume makes the last factor tend to zero. Young's
inequality bounds the first integral uniformly, so \(F\in L^1\)
and \(du\in L^2\). The boundary pairing with \(d(\chi_R^2)\)
now tends to zero. Also \(0\le\tr(S^2)\le u^2\le T^2\).
Dominated convergence gives
\(\int_M(F-u+\tr(S^2))\,\omega^m=0\). Adding the elementary identity
\(T-u=(T-u)^2/T+u-u^2/T\) proves \eqref{ext:finite-identity}.
\begin{changed}
Finally put \(v=T-u\ge0\). By \eqref{eq:complete-trace},
\[
  \bigl(\Delta-u/T\bigr)v\le0 .
\]
The zeroth-order coefficient is nonpositive. If \(v\) vanishes at one
point, the strong minimum principle gives \(v\equiv0\) on the connected
manifold \(M\). Equation~\eqref{eq:complete-trace} then gives
\(0=F+\tr(S^2)-T\ge F\), so \(\nabla df=0\).
\end{changed}
\end{proof}

For an intersection formula on a compactification one must also
identify the integrals with logarithmic Chern numbers and compute
the boundary current of \(\log|\bigwedge^d df|^2\). \begin{changed}
For a nonconstant weight-one period map on a punctured compact curve
$C\setminus D$ with unipotent local monodromy, the pullback Siegel
metric induces a singular metric on the logarithmic tangent line
$T_C(-D)$. At each $p\in D$, its negative first Chern current has an
atom of mass $\min_{i,j}\operatorname{ord}_p\theta_{ij}$, where
$(\theta_{ij})$ represents the logarithmic Higgs field in holomorphic
frames of the canonical extensions and a local frame for
$\Omega_C^1(\log D)$ \cite[Lemma~4.2]{SchwarzDefects}.\\
\end{changed}

\noindent\textbf{Acknowlegements.} 
The first named author is partially supported by the National Natural Science Foundation of China [Grant No. 11901530] and Zhejiang Provincial Natural Science Foundation of China (No. LZYQ25A010001). The second named author is partially supported by the National Key Research and Development Program of China (NKPs) [Grant No. 2024YFA1013201], the Natural Science Foundation of Chongqing (NSFCQ) [Grant No. CSTB2024NSCQ-LZX0040], the Special Project of Chongqing Municipal Science and Technology Bureau [Grant No. 2025CCZ015]. \\

\noindent\textbf{AI Declaration.} ChatGPT and Kimi were used to assist with exposition, refine certain arguments, and check steps in the proofs. The authors verified and completed all mathematical arguments and take full responsibility for the final manuscript.

\end{document}